\documentclass[10pt,a4paper]{article}
\usepackage[a4paper,margin=15mm]{geometry}
\usepackage[T1]{fontenc}
\usepackage{amsmath,amssymb,amsthm}
\usepackage{microtype}
\usepackage[hidelinks]{hyperref}
\newtheorem{theorem}{Theorem}[section]
\newtheorem{lemma}[theorem]{Lemma}

\newtheorem{corollary}[theorem]{Corollary}
\newcommand{\E}{\mathbb E}
\newcommand{\Prob}{\mathbb P}
\title{An Ore-type degree condition for packing independent transversals}
\author{Xin Zhang\\
School of Mathematics and Statistics, Xidian University\\
Xi'an 710071, China\\
\texttt{xzhang@xidian.edu.cn}}
\date{}
\begin{document}
\maketitle
\begin{abstract}
An independent transversal is an independent set that meets each part of
a graph partition exactly once. For every $0<\varepsilon<1$, we prove
that there are $\nu>0$ and $n_0$ such that, if a graph has any number
of independent parts of size $n\ge n_0$, each vertex has at most
$\nu n$ neighbors in any one part, and
$d(u)+d(v)\le 2(1-\varepsilon)n$ for every edge $uv$, then its vertex
set can be partitioned into $n$ independent transversals. In
particular, this confirms a 2007 conjecture of Loh and Sudakov that, for
every fixed $\varepsilon>0$, a graph with independent parts of size
$n$, maximum degree at most $(1-\varepsilon)n$, and local degree
$o(n)$ has $n$ disjoint independent transversals for sufficiently
large $n$. The leading constant $2$ in our degree sum condition is
sharp even when each pair of parts induces a matching.
\end{abstract}

\section{Introduction}

Let $G$ be a finite graph whose vertices are partitioned into independent
sets, called \emph{parts}. An \emph{independent transversal} is an
independent set containing exactly one vertex from each part. If every
part has size $n$, then $n$ disjoint independent transversals cover all
vertices of $G$. We call such a collection a \emph{full packing}. A full
packing gives a proper coloring of $G$ with $n$ colors in which each
part contains every color exactly once. To obtain the coloring, give
each transversal its own color. Conversely, the color classes of any
such coloring form a full packing. This coloring is called a
\emph{strong coloring} for the given partition.

Write $\Delta(G)$ for the maximum degree of $G$. Haxell
\cite{Haxell1995,HaxellList} proved that $G$ has an independent
transversal if every part has size at least $2\Delta(G)$. A smaller
part size suffices if no vertex has many neighbors in a single part.
The \emph{local degree} of $G$ is the largest number of neighbors that
a vertex has in any one part. Loh and Sudakov \cite{LS} showed that
when the local degree is $o(\Delta(G))$, parts of size
$(1+o(1))\Delta(G)$ suffice for an independent transversal. Glock and
Sudakov \cite{GS} and Kang and Kelly \cite{KK} obtained related results
using the average degree of the vertices in each part.

For a full packing, the question is how large the parts must be to
guarantee disjoint independent transversals covering every vertex.
Haxell \cite{Haxell} studied this question under a maximum degree
bound. When the local degree is small, Loh and Sudakov \cite{LS}
showed that parts of size at least $(2+o(1))\Delta(G)$ suffice for
a full packing. They conjectured that the coefficient $2$ can be
replaced asymptotically by $1$. More precisely, they conjectured that
for every $0<\varepsilon<1$ there is a constant $\gamma>0$ such that
a graph with parts of size at least $n$, maximum degree at most
$(1-\varepsilon)n$, and local degree at most $\gamma n$ has $n$
disjoint independent transversals. When the parts have size exactly
$n$, these transversals form a full packing. Chakraborti and Tran
\cite{CT} proved that, for a suitable choice of $\gamma$, the same
hypotheses guarantee at least $(1-\varepsilon)n$ disjoint independent
transversals.

A bound on the average degree in each part is insufficient for a full
packing. Chakraborti and Tran \cite{CT} gave
examples with parts of size $n$, local degree two, and average degree
at most $(1-\varepsilon)n$ in every part, yet every packing leaves a
positive fraction of each part uncovered. We instead consider the
degrees at the two ends of each edge. Write $d_G(v)$, or simply $d(v)$,
for the degree of a vertex $v$. A bound on $d(u)+d(v)$ for every edge
$uv$ allows a vertex to have degree greater than $(1-\varepsilon)n$
provided that its neighbors have correspondingly smaller degrees.

Degree sum conditions go back to Ore \cite{Ore}, who proved that a
graph on $N\ge 3$ vertices has a Hamilton cycle if every two distinct
nonadjacent vertices have degree sum at least $N$. In graph packing,
the maximum of $d(u)+d(v)$ over edges $uv$ is called the
\emph{Ore-degree} \cite{KKY}. For colorings, Kierstead and Kostochka
\cite{Kier} proved that if $d(u)+d(v)\le 2k-1$ for every edge $uv$,
then the graph has a proper $k$-coloring in which the sizes of the
color classes differ by at most one. In a strong coloring, each color
class must also meet every prescribed part exactly once. Our main
result shows that a degree sum bound guarantees such a coloring when
the local degree is small.

\begin{theorem}\label{th:main}
For every $0<\varepsilon<1$ there are $\nu>0$ and $n_0$ with the
following property. Let $G$ have any finite number of independent
parts, each of size $n\ge n_0$, and suppose that the local degree of
$G$ is at most $\nu n$. If every edge $uv$ satisfies
\begin{equation}\label{eq:ore}
 d_G(u)+d_G(v)\le 2(1-\varepsilon)n,
\end{equation}
then $G$ has a full packing.
\end{theorem}

To see how Theorem~\ref{th:main} implies the conjecture of Loh and
Sudakov, suppose that $\Delta(G)\le(1-\varepsilon)n$. Then every edge
$uv$ satisfies \eqref{eq:ore}, since each endpoint has degree at most
$(1-\varepsilon)n$. If the parts have size at least $n$, retain any
$n$ vertices in each part. This can only decrease the degrees and the
local degree. Now take $\gamma=\min\{\nu,1/n_0\}$ in the conjecture.
For $n\ge n_0$, Theorem~\ref{th:main} gives a full packing of the
retained vertices. For $n<n_0$, the local degree is at most
$\gamma n<1$, so there are no edges. Label the retained vertices in
each part from $1$ to $n$. The vertices with any one label form an
independent transversal. Thus in both cases the original graph has
$n$ disjoint independent transversals.

Two examples illustrate the degree sum condition \eqref{eq:ore} and
show that the constant $2$ is sharp.

For the first example, let $G$ have one part $V_0$ and
$m=\lfloor 2(1-\varepsilon)n\rfloor-1$ other parts, each of size $n$.
Label the vertices in every part from $1$ to $n$. Join vertices with
equal labels between $V_0$ and each of the other parts, and add no
other edges. Each vertex in $V_0$ has degree $m$, and each vertex in
another part has degree one. Thus the local degree is one and every
edge $uv$ satisfies
\[
 d_G(u)+d_G(v)=m+1=\lfloor 2(1-\varepsilon)n\rfloor
 \le 2(1-\varepsilon)n.
\]
For $0<\varepsilon<1/2$ and sufficiently large $n$, the maximum degree
$m$ is greater than $n$. Thus the maximum degree condition in the
Loh--Sudakov conjecture does not apply to this graph. Nevertheless,
Theorem~\ref{th:main} guarantees that $G$ has a full packing.

For the second example, let $G$ have $n+1$ parts of size $n$. Label
the vertices in each part from $1$ to $n$, and join vertices with
equal labels in every pair of distinct parts. Each vertex has degree
$n$, so the degree sum on every edge is $2n$. Moreover, each pair of
parts induces a matching. Any transversal contains $n+1$ vertices,
and two of them must have the same label. These two vertices are
adjacent, so $G$ has no independent transversal. Hence the leading
constant $2$ in \eqref{eq:ore} is sharp.

\subsection{Clique factors with a growing number of parts}

An independent transversal becomes a clique if we take the complement
between parts. More precisely, suppose that $G$ has $r\ge 2$ parts of
size $n$. Form a graph $F$ on the same parts by joining two vertices
in distinct parts exactly when they are nonadjacent in $G$. An
independent transversal of $G$ is then a clique of order $r$ in $F$.
Conversely, since the parts of $F$ are independent, every clique of
order $r$ meets each part exactly once and is an independent
transversal of $G$. Thus a full packing in $G$ is equivalent to a
partition of $F$ into cliques of order $r$, called a
\emph{$K_r$-factor}.

Each vertex has $(r-1)n$ possible neighbors outside its part, so
$d_G(v)=(r-1)n-d_F(v)$. For a missing edge $uv$ between distinct
parts of $F$, the corresponding edge of $G$ therefore satisfies
\begin{equation}\label{eq:ore-complement}
 d_G(u)+d_G(v)\le 2(1-\varepsilon)n
 \quad\Longleftrightarrow\quad
 d_F(u)+d_F(v)\ge 2(r-2+\varepsilon)n.
\end{equation}
The local degree of $G$ is at most $\nu n$ exactly when each vertex of
$F$ has at most $\nu n$ nonneighbors in any other part. Under this
local condition, Theorem~\ref{th:main} and \eqref{eq:ore-complement}
give a $K_r$-factor whenever the stated lower bound on the degree sum
holds for every missing edge between distinct parts. Both $\nu$ and
the threshold for $n$ are independent of $r$. For ordinary graphs,
K\"uhn, Osthus and Treglown \cite{KOT} determined asymptotic Ore-type
thresholds for factors consisting of copies of a fixed graph.

A related question asks how many neighbors each vertex must have in
each of the other parts to guarantee a $K_r$-factor.
A conjecture of Fischer and of K\"uhn and
Osthus \cite{CT} asserts that
$(1-1/r)n$ neighbors in each other part suffice for a $K_r$-factor,
apart from one exceptional graph when $n$ is odd and divisible by $r$. For
fixed $r$ and $\gamma>0$, Lo and Markstr\"om \cite{LM} proved that
$(1-1/r+\gamma)n$ neighbors in each other part suffice for all
sufficiently large $n$. Keevash and Mycroft \cite{KM} proved the
conjecture itself for each fixed $r$ and all sufficiently large $n$ in
terms of $r$. Requiring one extra neighbor in each other part excludes
the exceptional graph, so their theorem gives the following lemma
\cite{KM}.

\begin{lemma}\label{lem:km-factor}
For each integer $r\ge 2$ there is an integer $n_r$ with the following
property. Let $F$ have $r$ independent parts of size $n\ge n_r$. If
each vertex has at least $(1-1/r)n+1$ neighbors in each other part,
then $F$ has a $K_r$-factor.
\end{lemma}

Fix $\delta>0$ and suppose that each vertex has at least
$(1-1/r+\delta/r)n$ neighbors in each other part. This degree exceeds
the conjectured threshold by $\delta n/r$. Under this condition,
Chakraborti and Tran \cite{CT} obtained at least
$(1-\eta)n$ disjoint cliques of order $r$ for each fixed $\eta>0$.
The following result gives a $K_r$-factor when $n$ is above a threshold
depending only on $\delta$, independently of $r$.

\begin{corollary}\label{cor:cliques}
For every $0<\delta<1$ there is an integer $N(\delta)$ with the
following property. Let $r\ge 2$ and let $F$ have $r$ independent
parts of size $n\ge N(\delta)$. If each vertex has at least
$n-(1-\delta)n/r$ neighbors in each other part, then $F$ has a
$K_r$-factor.
\end{corollary}

\begin{proof}
Take $\nu$ and $n_0$ from Theorem~\ref{th:main} with
$\varepsilon=\delta$. Let $G$ be the graph of missing edges between
distinct parts of $F$. Each vertex of $G$ has at most
$(1-\delta)n/r$ neighbors in any other part, and hence has degree at
most
\[
 (r-1)\frac{(1-\delta)n}{r}\le(1-\delta)n.
\]
If $r\ge(1-\delta)/\nu$ and $n\ge n_0$, then $G$ satisfies both
degree conditions of Theorem~\ref{th:main}. The resulting full packing
of $G$ gives a $K_r$-factor in $F$.
There are only finitely many integers $r\ge 2$ with
$r<(1-\delta)/\nu$. For each of them, Lemma~\ref{lem:km-factor}
gives a threshold $n_r$ for the part size. If $n\ge n_r$ and
$\delta n/r\ge 1$, then every vertex of $F$ has at least
$(1-1/r)n+1$ neighbors in each other part. Thus the lemma gives a
$K_r$-factor. Taking $N(\delta)$ large enough to satisfy these
conditions for all such $r$ completes the proof.
\end{proof}

\subsection{List and correspondence colorings}

Independent transversals also describe colorings in which each vertex
must choose a color from its own list. In a \emph{correspondence cover}
of a graph $B$, each vertex has a list of choices, and each edge $uv$
has a matching between the lists at $u$ and $v$. A matched pair is a
\emph{forbidden pair}, meaning that its two choices cannot be used
together. A \emph{correspondence coloring} selects one choice from
each list and avoids every forbidden pair. Ordinary \emph{list coloring}
is the special case in which equal colors are matched across each edge.

To express this as a transversal problem, form a graph $H$ with one
part for each list and one vertex for each choice in that list. Join
two vertices precisely when they form a forbidden pair. A coloring of
the cover is then an independent transversal of $H$. Two colorings are
\emph{disjoint} if they use different choices at every vertex of $B$.
Thus, when each list has size $k$, a full packing in $H$ gives $k$
disjoint colorings that together use every choice in every list.

The degree of a choice in $H$ counts its forbidden partners. For an
ordinary list coloring, the degree of a color $c$ at a vertex $v$ is
the number of neighbors of $v$ whose lists also contain $c$. This is
the \emph{color degree} of $c$ at $v$. When every choice has degree at
most $d$, Cambie, Cames van Batenburg, Davies and Kang \cite{CCDK}
proved that lists of size $2d+o(d)$ suffice for a full packing. They
conjectured that $d+o(d)$ suffices for both list and correspondence
colorings. The following corollary proves their conjecture and allows
choices of higher degree when their forbidden partners have lower degree.

\begin{corollary}\label{cor:cover}
Fix $0<\varepsilon<1$. For all sufficiently large $k$, a
correspondence cover with $k$ choices in each list admits $k$ disjoint
colorings if the degrees of the two choices in every forbidden pair
sum to at most $2(1-\varepsilon)k$. In particular, when every choice
has degree at most $d$, the least list size that guarantees a full
packing is $d+o(d)$ for both list and correspondence colorings.
\end{corollary}

\begin{proof}
Let $H$ be the graph of forbidden pairs. Since the forbidden pairs
between any two lists form a matching, $H$ has local degree at most
one. The degree sum condition on forbidden pairs is precisely
\eqref{eq:ore} for $H$ with $n=k$. For sufficiently large $k$,
Theorem~\ref{th:main} gives a full packing of $H$, which corresponds
to $k$ disjoint colorings of the cover.
Now suppose that every choice has degree at most $d$. Fix $\xi>0$
and set $\varepsilon=\xi/(1+\xi)$. If $k\ge(1+\xi)d$, then every
forbidden pair has degree sum at most
$2d\le 2(1-\varepsilon)k.$
By the first assertion, such lists admit a full packing for
sufficiently large $d$.
For the lower bound, fix any integer $1\le k\le d$ and give every
vertex of $K_{d+1}$ the same list of $k$ colors. Each choice has degree
$d$. A proper coloring of $K_{d+1}$ requires $d+1$ distinct colors,
so these lists admit no proper coloring. Thus the least sufficient
list size is at least $d+1$. Since $\xi>0$ is arbitrary, the upper and lower bounds
show that this size is $d+o(d)$ for both list and correspondence
colorings.
\end{proof}

Cambie, Cames van Batenburg, Davies, and Kang \cite{CCDKDegree} also
proposed bounds in terms of the maximum degree of the underlying
graph. They conjectured that
every graph $B$ has a full packing from any lists of size
$\Delta(B)+1$. For correspondence coloring, they conjectured that
lists of size $2\lceil(\Delta(B)+1)/2\rceil$ suffice.
Corollary~\ref{cor:cover} gives the asymptotic form of both bounds.
Indeed, a choice at $v$ has at most one forbidden partner for each
neighbor of $v$, so its degree is at most $d_B(v)\le\Delta(B)$.
Thus lists of size $\Delta(B)+o(\Delta(B))$ suffice for a full packing
of both list and correspondence colorings. 

For bipartite graphs, smaller lists suffice. When every choice has at
most $d$ forbidden partners, Cambie and Kang \cite{CK} showed that
lists of size $O(d/\log d)$ suffice for one correspondence coloring.
Zhang \cite{Zhang} proved that the same list size suffices for a full
packing, solving a conjecture of Cambie, Cames van Batenburg, Davies,
and Kang \cite{CCDK}.

For correspondence covers of $K_r$, Yuster \cite{Yuster} defined
$f(r)$ to be the least integer such that a full packing exists for
every list size $k\ge f(r)$. The conjectured value is $r$ for even
$r$ and $r+1$ for odd $r$. Zhang \cite{ZhangYuster} proved that
$f(r)\le r+O(r^{20/21})$. Corollary~\ref{cor:cover} also gives the
asymptotic relation $f(r)=r+o(r)$. To see this, note that a choice
has at most one forbidden partner in each of the other $r-1$ lists.
For every fixed $\xi>0$ and all sufficiently large $r$, the corollary
therefore gives a full packing for every $k\ge(1+\xi)(r-1)$.
Conversely, assigning the same $r-1$ colors to every vertex of $K_r$
leaves no proper coloring, so $f(r)\ge r$.

\subsection{Outline of the proof and organization of the paper}

Section~\ref{sec:partial} proves the theorem for local degree at most
$n^{1/8}$ by extending a partial coloring to all vertices.
Section~\ref{sec:choose} constructs this partial coloring in rounds,
using \eqref{eq:ore} to bound the average of the two weights for a
color available at both ends of an edge.
Section~\ref{sec:completion} chooses available colors so that adjacent
uncolored vertices have disjoint sets of choices and each part has a
perfect matching from its uncolored vertices to its unused colors.
Section~\ref{sec:reduce} proves the general case by repeatedly splitting
the parts and combining the packings obtained in the resulting graphs.

\section{A full packing at local degree at most \texorpdfstring{$n^{1/8}$}{the eighth root of n}}\label{sec:partial}

\begin{theorem}\label{th:small-local}
Fix $0<\varepsilon<1$. For all sufficiently large $n$, let $G$ have independent parts of size $n$, with any finite number of parts. Suppose each vertex has at most $n^{1/8}$ neighbors in any one part. If every edge $uv$ satisfies $d_G(u)+d_G(v)\le 2(1-\varepsilon)n$, then $G$ has a full packing.
\end{theorem}

Use the same $n$ colors in every part. We first color some vertices so that adjacent colored vertices have different colors. In each part we also require the colored vertices to have distinct colors. If a part has $M$ uncolored vertices, it has $M$ unused colors, since each of its $n-M$ colored vertices uses a different color.

For an uncolored vertex $v$ and an unused color $c$ in its part, the pair $(v,c)$ is \emph{available} exactly when no colored neighbor of $v$ has color $c$. In a given part, let $X$ be a set of uncolored vertices and $Y$ a set of unused colors. Write $b(X,Y)$ for the number of available pairs in $X\times Y$. In different parts, the available pairs $(v,c)$ and $(u,c)$ \emph{conflict} when $uv\in E(G)$. Write $R_{v,c}$ for the number of available pairs conflicting with $(v,c)$.

Let $S$ be a set of available pairs across all parts. Fix a part with $M>0$ uncolored vertices. A \emph{perfect matching} in this part assigns a distinct unused color $c$ to each uncolored vertex $v$ using pairs $(v,c)\in S$. Such a matching exists if every set $X$ of uncolored vertices and every set $Y$ of unused colors in the part satisfy
\begin{equation}\label{eq:hall-product}
 |X|+|Y|=M+1\quad\Longrightarrow\quad
 (v,c)\in S\ \text{for some }v\in X\text{ and }c\in Y .
\end{equation}
We use Hall's theorem \cite{Hall} to prove that \eqref{eq:hall-product} suffices.

\begin{lemma}\label{lem:hall-matching}
Let a finite bipartite graph have vertex classes $A$ and $B$ of the same size. For $X\subseteq A$, let $N(X)\subseteq B$ be the set of vertices with a neighbor in $X$. If $|N(X)|\ge |X|$ for every $X\subseteq A$, the graph has a perfect matching.
\end{lemma}

Assume \eqref{eq:hall-product}. For each $X$, let $N(X)$ consist of the colors $c$ for which $(v,c)\in S$ for some $v\in X$. Suppose $|N(X)|<|X|$ for some $X$. Since both sizes are integers, $|N(X)|\le |X|-1$. The number of unused colors outside $N(X)$ is therefore
\[
 M-|N(X)|\ge M-(|X|-1)=M+1-|X|.
\]
Choose exactly $M+1-|X|$ of these colors to form $Y$. Then $|X|+|Y|=M+1$, but $Y$ is disjoint from $N(X)$, so $S$ contains no pair in $X\times Y$. This contradicts \eqref{eq:hall-product}. Hence $|N(X)|\ge|X|$ for every $X$. Apply Lemma~\ref{lem:hall-matching} to the bipartite graph on the $M$ uncolored vertices and $M$ unused colors with edge set given by the pairs of $S$ in this part. Its perfect matching assigns distinct colors to all $M$ vertices. It uses all $M$ unused colors.

We write $\log$ for the natural logarithm. The next lemma gives a partial coloring that leaves many available pairs in every product $X\times Y$ in \eqref{eq:hall-product}. Each available pair conflicts with few pairs in other parts. The proof of Lemma~\ref{lem:partial} appears in Section~\ref{sec:remaining-pairs}.

\begin{lemma}\label{lem:partial}
Assume the hypotheses of Theorem~\ref{th:small-local} and put $\eta=\varepsilon^2/128$. For all sufficiently large $n$, there exist a proper partial coloring of $G$ and a real number $m$ with
\begin{equation}\label{eq:remaining-size}
 \frac{n}{2\log^2 n}\le m\le\frac{n}{\log^2 n}
\end{equation}
such that the following three properties hold for this coloring.
\begin{enumerate}
\item The colored vertices in each part have distinct colors.
\item Every available pair $(v,c)$ satisfies
\begin{equation}\label{eq:terminal-conflicts}
 R_{v,c}\le 3m^2/n.
\end{equation}
\item Fix any part with $M>0$ uncolored vertices. If $X$ is a set of uncolored vertices in this part and $Y$ is a set of colors unused there, with $|X|+|Y|=M+1$, then
\begin{equation}\label{eq:terminal-count}
 b(X,Y)\ge\eta m\min\{|X|,|Y|\}.
\end{equation}
\end{enumerate}
\end{lemma}

The next lemma gives a set of pairs that meets every such product and contains no two conflicting pairs from different parts. The proof of Lemma~\ref{lem:hall-select} appears in Section~\ref{sec:completion}.

\begin{lemma}\label{lem:hall-select}
Fix $\eta>0$ and take $n$ sufficiently large in terms of $\eta$. Let $G$ have independent parts of size $n$ and maximum degree at most $2n$. Fix a proper partial coloring from the same $n$ colors in every part. Suppose the colored vertices in each part have distinct colors. Let $m$ satisfy \eqref{eq:remaining-size}. For this coloring, assume \eqref{eq:terminal-conflicts} for every available pair and \eqref{eq:terminal-count} for every $X,Y$ as in Lemma~\ref{lem:partial}.

Among the vertex-color pairs that remain available in all parts under this coloring, one can choose a set $S$ with both of the following properties.
\begin{enumerate}
\item For every edge $uv$ and color $c$, at most one of $(u,c)$ and $(v,c)$ belongs to $S$.
\item In each part with $M>0$ uncolored vertices, take any set $X$ of uncolored vertices and any set $Y$ of colors unused in that part. If $|X|+|Y|=M+1$, then $S\cap(X\times Y)\ne\varnothing$.
\end{enumerate}
\end{lemma}

\begin{proof}[Proof of Theorem~\ref{th:small-local}]
Fix $\varepsilon$ and take $n$ large enough for Lemma~\ref{lem:partial} and for Lemma~\ref{lem:hall-select} with $\eta=\varepsilon^2/128$. By Lemma~\ref{lem:partial}, choose a partial coloring and $m$ satisfying \eqref{eq:remaining-size}--\eqref{eq:terminal-count}. Each nonisolated vertex $v$ has a neighbor $u$, so $d_G(v)\le d_G(v)+d_G(u)\le2(1-\varepsilon)n$. Thus $\Delta(G)\le2n$, and Lemma~\ref{lem:hall-select} gives a single set $S$ of available pairs across all parts.

In each part with $M>0$, the second property of $S$ gives \eqref{eq:hall-product}. As shown in the proof of sufficiency for \eqref{eq:hall-product}, this gives $|N(X)|\ge |X|$ for every set $X$ of uncolored vertices. Lemma~\ref{lem:hall-matching} therefore gives a perfect matching to the $M$ unused colors in that part.
Use these matchings in all remaining parts. Each matched pair was available, so its color differs from those of all previously colored neighbors. Two newly colored neighbors receive different colors by the first property of $S$, since both matched pairs belong to $S$. Every part now uses every color exactly once. The $n$ color classes are therefore disjoint independent transversals and cover all vertices.
\end{proof}

\section{Constructing the partial coloring}\label{sec:choose}

Assume the hypotheses of Lemma~\ref{lem:partial}. Every nonisolated vertex has degree at most the degree sum on any incident edge, so \eqref{eq:ore} gives
\begin{equation}\label{eq:max-degree}
 d_G(v)\le\Delta(G)\le 2n \qquad(v\in V(G)).
\end{equation}
Start with all vertices uncolored and the same $n$ colors in each part.

\subsection{One round of coloring}\label{sec:round-rule}
At the start of a round, a vertex-color pair $(v,c)$ is available if $v$ is uncolored, $c$ is unused in the part containing $v$, and no neighbor of $v$ has color $c$. Write $z_{v,c}^{(j)}$ for its weight after $j$ completed rounds, so $z_{v,c}^{(0)}=1$. In calculations for round $j+1$, write $z_{v,c}=z_{v,c}^{(j)}$ for the weight at its start.

Several pairs in the same part can be used together if they have distinct vertices and distinct colors. Across parts, adjacent vertices must receive different colors. Call a selection \emph{compatible} if it meets these requirements.

For a compatible selection, give $v$ color $c$ for each selected pair $(v,c)$. Since $v$ has been colored, remove all pairs with vertex $v$. Since $c$ has been used in the part containing $v$, remove $c$ from the choices at every other vertex in that part. Finally, remove $c$ from the choices at every neighbor of $v$, since a neighbor must receive a different color. After these deletions for all selected pairs, the pairs left are exactly those available for the next round.

For a set $T$ of pairs, let $z(T)$ be the sum of $z_{v,c}$ over the members $(v,c)$ of $T$ that are currently available. For an uncolored vertex $v$, let $P_v$ consist of the available pairs with vertex $v$. Then $z(P_v)$ is the sum over the colors still available at $v$. For an unused color $c$ in a part $V$, let $P_{V,c}$ consist of the available pairs with color $c$ in $V$. Then $z(P_{V,c})$ is the sum over the vertices of $V$ that can still receive $c$. When specifying the round, we write $P_v^{(j)}$ and $P_{V,c}^{(j)}$ for these sets after $j$ rounds. For any set $T$, $z^{(j)}(T)$ sums $z_{v,c}^{(j)}$ over the pairs $(v,c)\in T$ available at that time. All sets and weights in a selection probability are taken at the start of the round.

Initially each sum has $n$ terms of weight one. For round $j+1$ write $s=s_j$, where
\begin{equation}\label{eq:round-scale}
 p=n^{-1/3},\qquad s_j=(1-p)^j,\qquad s_0=1,\qquad s_{j+1}=(1-p)s_j.
\end{equation}

For an available pair $f=(v,c)$, write $z_f=z_{v,c}$ and $x_f=z_f/(s_jn)$. Suppose $p x_f\le1$ for every available pair. In round $j+1$, include each available pair $f$ in $S$ independently with probability
\begin{equation}\label{eq:selection-probability}
 \pi_f=p x_f=\frac{p z_f}{s_jn}.
\end{equation}

Let $I_f$ equal one if $f\in S$ and zero otherwise. For any set $T$ of available pairs define $x(T)=\sum_{f\in T}x_f$. By \eqref{eq:selection-probability}, the expected number selected in $T$ is
\begin{equation}\label{eq:selection}
 \E|S\cap T|=\sum_{f\in T}\E I_f=\sum_{f\in T}p x_f=p\,x(T).
\end{equation}

Fix a pair $(v,c)$ available after $j$ rounds. A neighbor of $v$ can receive $c$ only through one of the pairs in $C_{v,c}^{(j)}$, where
\begin{equation}\label{eq:conflict-set}
 \begin{aligned}
 C_{v,c}^{(j)}&=\{(u,c)\mid uv\in E(G)\text{ and }(u,c)\text{ is available after }j\text{ rounds}\},\\
 R_{v,c}^{(j)}&=|C_{v,c}^{(j)}|.
 \end{aligned}
\end{equation} The total normalized weight of the pairs in $C_{v,c}^{(j)}$ is
\begin{equation}\label{eq:conflict-weight-sum}
 Q_{v,c}^{(j)}=x(C_{v,c}^{(j)})
 =\frac{1}{s_jn}\sum_{(u,c)\in C_{v,c}^{(j)}}z_{u,c}^{(j)} .
\end{equation}

For each pair $f=(v,c)$ available at the start of round $j+1$, write $Q_f=Q_{v,c}^{(j)}$ and set
\begin{equation}\label{eq:update}
 z_f^+=z_f(1+pQ_f).
\end{equation}
If $f$ remains available after round $j+1$, its weight at the start of the next round is
\begin{equation}\label{eq:retained-weight}
 z_f^{(j+1)}=z_f^+ .
\end{equation}

\subsection{Three counts in one round}\label{sec:counts}

Fix the state after $j$ rounds. We estimate three quantities after round $j+1$. The first is the number of neighbors of $v$ at which color $c$ is still available. The second is the total weight at one uncolored vertex or at one unused color in a part. The third is the total weight of available pairs in $X\times Y$, where $X$ is a set of vertices and $Y$ is a set of colors in the same part.

For each of the three quantities and any set $D$ of pairs available
at the start of the round, define
\begin{equation}\label{eq:count-sum}
 Z(D)=\sum_f b_f{\bf1}_{\{D\cap A_f=\varnothing\}}.
\end{equation}
The sum runs over the available pairs $f$ specified in each case.
The term for $f$ equals $b_f$ if $D\cap A_f=\varnothing$ and is
zero otherwise. This defines $Z(D)$ even when $D$ contains incompatible
pairs. Now fix a compatible set $S$ and give $v$ color $c$ for each
$(v,c)\in S$. We relate $Z(S)$ to the counts in the resulting coloring.

First fix an available pair $(v,c)$. Sum over the pairs $f=(u,c)$ in the conflict set \eqref{eq:conflict-set}. Write $U_f$ for the part containing $u$ and put
\begin{equation}\label{eq:conflict-sum}
 b_f=1,\qquad A_f=P_u\cup P_{U_f,c}.
\end{equation}
Suppose $(v,c)$ remains available after the round. Each neighbor $u$ counted by $R_{v,c}^{(j+1)}$ is still uncolored, and $c$ is still unused in $U_f$. Hence $S\cap A_f=\varnothing$ for $f=(u,c)$. By \eqref{eq:count-sum} and \eqref{eq:conflict-sum}, the term for this pair equals one. Distinct neighbors give distinct terms, so
\begin{equation}\label{eq:conflict-after}
 R_{v,c}^{(j+1)}\le Z(S).
\end{equation}

Fix a part $V$. For an uncolored vertex $v\in V$, sum over the pairs $(v,d)\in P_v$. If $v$ stays uncolored, $(v,d)$ remains available exactly when no vertex in $V$ and no neighbor of $v$ receives $d$.

For an unused color $c$ in $V$, sum over the pairs $(u,c)\in P_{V,c}$. If $c$ stays unused in $V$, $(u,c)$ remains available exactly when $u$ stays uncolored and no neighbor of $u$ receives $c$. In both sums take $b_f=z_f^+$ in \eqref{eq:count-sum}. The sets of pairs are
\begin{equation}\label{eq:one-sum}
\begin{aligned}
 A_{(v,d)}&=P_{V,d}\cup C_{v,d}^{(j)}
     &&\text{in the sum at vertex }v,\\
 A_{(u,c)}&=P_u\cup C_{u,c}^{(j)}
     &&\text{in the sum at color }c\text{ in }V.
\end{aligned}
\end{equation}
In the vertex sum suppose $v$ stays uncolored, and in the color sum suppose $c$ stays unused in $V$. In each sum the pairs $f$ that remain available are exactly those with $S\cap A_f=\varnothing$. For the vertex or color in this sum, write
\begin{equation}\label{eq:weight-pair-set}
 H_i=\begin{cases}
 P_v^{(i)} & \text{at an uncolored vertex }v,\\
 P_{V,c}^{(i)} & \text{at an unused color }c\text{ in }V
 \end{cases}
 \qquad\text{after }i\text{ rounds}.
\end{equation}
Thus the pairs in $H_{j+1}$ are exactly the pairs in $H_j$ whose terms in \eqref{eq:count-sum} equal $z_f^+$. By \eqref{eq:retained-weight}, each such term is the weight of its pair after round $j+1$. Hence
\begin{equation}\label{eq:one-after}
 Z(S)=z^{(j+1)}(H_{j+1}).
\end{equation}

Finally, fix a set $X$ of uncolored vertices in one part and a set $Y$ of unused colors there. Suppose every vertex of $X$ stays uncolored and every color of $Y$ stays unused in this part. An initially available pair $f=(u,d)\in X\times Y$ then remains available exactly when no neighbor of $u$ receives $d$. For the sum over these initially available pairs take
\begin{equation}\label{eq:product-sum}
 b_f=z_f^+,\qquad A_f=C_{u,d}^{(j)}.
\end{equation}
By \eqref{eq:product-sum}, its term in \eqref{eq:count-sum} is $z_f^+$ if it remains available and zero otherwise. By \eqref{eq:retained-weight}, summing these terms gives
\begin{equation}\label{eq:product-after}
 Z(S)=z^{(j+1)}(X\times Y).
\end{equation}

\subsection{Bounds through successive rounds}

Let $J$ be the first index for which $s_J\le1/\log^2 n$, and stop after round $J$. Since $s_0=1$ and $s_j\to0$ by \eqref{eq:round-scale}, $J$ exists and is positive for large $n$. Minimality gives $s_{J-1}>1/\log^2 n$. Hence
\begin{equation}\label{eq:stopping-scale}
 \frac1{2\log^2 n}\le\frac{1-p}{\log^2 n}<s_J=(1-p)s_{J-1}\le\frac1{\log^2 n}.
\end{equation}
Thus $m=ns_J$ satisfies \eqref{eq:remaining-size}.

After $j$ rounds, let $H_j$ be the set of available pairs at an uncolored vertex or at an unused color in its part, as in \eqref{eq:weight-pair-set}. Write $E_j$ for the nonnegative allowance after $j$ rounds. For every available pair $(v,c)$ we require
\begin{equation}\label{eq:size}
 R_{v,c}^{(j)}\le s_j^2d_G(v)+E_js_j^2n .
\end{equation}
For every such set $H_j$ we require
\begin{equation}\label{eq:degree}
 |z^{(j)}(H_j)-s_jn|\le E_js_jn .
\end{equation}

Dividing \eqref{eq:size} by $s_j^2n$ and \eqref{eq:degree} by $s_jn$ gives the equivalent bounds
\begin{equation}\label{eq:scaled-counts}
 \frac{R_{v,c}^{(j)}}{s_j^2n}\le\frac{d_G(v)}n+E_j,\qquad
 \left|\frac{z^{(j)}(H_j)}{s_jn}-1\right|\le E_j .
\end{equation}
The quantities $d_G(v)/n$ and $1$ are the same in every round. Set
\begin{equation}\label{eq:error-step}
 E_0=p^{1/4},\qquad E_{j+1}=(1+52p)E_j \qquad(0\le j<J).
\end{equation}
The binomial theorem gives $1+52p\le(1+p)^{52}$, and $(1+p)(1-p)\le1$ gives $(1+p)^{52}\le(1-p)^{-52}$. By \eqref{eq:error-step}, \eqref{eq:round-scale}, and \eqref{eq:stopping-scale}, for $0\le j\le J$ we have
\begin{equation}\label{eq:uniform-error}
 p^{1/4}\le E_j=p^{1/4}(1+52p)^j
 \le p^{1/4}s_j^{-52}\le n^{-1/12}(2\log^2 n)^{52}=o(1).
\end{equation}

\begin{lemma}\label{lem:weights}
Fix $0\le j<J$ and suppose \eqref{eq:size} holds after every $i\le j$ rounds, starting at $i=0$. For sufficiently large $n$, every pair available at the start of round $j+1$ satisfies
\begin{equation}\label{eq:weight-bounds}
 Q_{v,c}^{(j)}\le5,\qquad z_{v,c}^+\le4/\varepsilon .
\end{equation}
\end{lemma}
\begin{proof}
Keep $j$ fixed as in the lemma, and put $a=1-\varepsilon/2$. We claim that for each $0\le i\le j$, every edge $uv$ and color $c$ for which both $(u,c)$ and $(v,c)$ are available after $i$ rounds satisfy
\begin{equation}\label{eq:edge-average}
 \frac{z_{u,c}^{(i)}+z_{v,c}^{(i)}}{2}\le B_i,
 \qquad B_i=\frac{1}{1-a+as_i}.
\end{equation}
We prove \eqref{eq:edge-average} by induction on $i$. At $i=0$ both weights equal one, and $s_0=1$ gives $B_0=1$, so equality holds.

For the step from $i$ to $i+1$, first compare the two values of $B$. The denominator of $B_i$ is at least $1-a$, and it exceeds or equals $s_i$ since $1-a+as_i-s_i=(1-a)(1-s_i)\ge0$. Taking reciprocals in the two denominator bounds gives
\begin{equation}\label{eq:scalar-caps}
 B_i\le\frac{1}{1-a},\qquad s_iB_i\le1 \qquad(0\le i\le J).
\end{equation} By \eqref{eq:round-scale} and \eqref{eq:edge-average}, we have $B_{i+1}\ge B_i$ and
\begin{equation}\label{eq:scalar-bound}
 B_{i+1}-B_i=a(s_i-s_{i+1})B_iB_{i+1}=aps_iB_iB_{i+1}\ge aps_iB_i^2 .
\end{equation}

Assume \eqref{eq:edge-average} holds at $i$, where $0\le i\le j$. Fix an available pair $f=(v,c)$ and write $z_f=z_f^{(i)}$ and $Q_f=Q_{v,c}^{(i)}$. For each $g\in C_{v,c}^{(i)}$, write $z_g=z_g^{(i)}$. By the induction hypothesis at the edge joining the vertices of $f$ and $g$,
\[
 z_fz_g\le\left(\frac{z_f+z_g}{2}\right)^2\le B_i^2 .
\]
Write $\delta_f=z_f^+-z_f$ for the increment in round $i+1$. Substituting \eqref{eq:conflict-weight-sum} into \eqref{eq:update} and applying \eqref{eq:size} gives
\begin{equation}\label{eq:weight-change}
 \delta_f=pz_fQ_f=\frac{p}{s_i n}\sum_{g\in C_{v,c}^{(i)}}z_fz_g
 \le\frac{p B_i^2 R_{v,c}^{(i)}}{s_i n}
 \le ps_i B_i^2\bigl(d_G(v)/n+E_i\bigr).
\end{equation}

Fix $g=(u,c)\in C_{v,c}^{(i)}$. Apply \eqref{eq:weight-change} at $v$ and at $u$. The degree sum in \eqref{eq:ore} and the bound $E_i\le\varepsilon/2$ from \eqref{eq:uniform-error} give
\[
 \frac{\delta_f+\delta_g}{2}
 \le ps_i B_i^2\left(\frac{d_G(v)+d_G(u)}{2n}+E_i\right)
 \le aps_iB_i^2\le B_{i+1}-B_i
\]
by \eqref{eq:scalar-bound}. Adding this inequality to the induction hypothesis at $i$ gives
\begin{equation}\label{eq:updated-edge-average}
 \frac{z_f^++z_g^+}{2}
 =\frac{z_f+z_g}{2}+\frac{\delta_f+\delta_g}{2}
 \le B_i+(B_{i+1}-B_i)=B_{i+1}.
\end{equation}
For $i<j$, take an edge and a color for which both pairs are still available after round $i+1$. By \eqref{eq:retained-weight} their weights are the two updated weights in \eqref{eq:updated-edge-average}. This proves \eqref{eq:edge-average} at $i+1$. This completes the proof of \eqref{eq:edge-average} for all $0\le i\le j$.

We now prove the two bounds in \eqref{eq:weight-bounds}. First fix a pair $f=(v,c)$ available after $j$ rounds. For every $g\in C_{v,c}^{(j)}$, \eqref{eq:edge-average} gives $z_g^{(j)}\le z_f^{(j)}+z_g^{(j)}\le2B_j$. By \eqref{eq:conflict-set}, the sum in \eqref{eq:conflict-weight-sum} has $R_{v,c}^{(j)}$ terms. By \eqref{eq:size},
\[
 Q_{v,c}^{(j)}
 \le\frac{2B_j R_{v,c}^{(j)}}{s_j n}
 \le2s_j B_j\bigl(d_G(v)/n+E_j\bigr)
 \le 2(2+1/2)=5 ,
\]
since $s_jB_j\le1$ by \eqref{eq:scalar-caps}, $d_G(v)\le2n$ by \eqref{eq:max-degree}, and $E_j\le1/2$ by \eqref{eq:uniform-error} for large $n$.

For the second bound, start with all weights equal to one. Suppose every available pair has weight at most $4/\varepsilon$ after $i$ rounds, where $0\le i\le j$. For an available pair $f=(v,c)$ with a partner $g\in C_{v,c}^{(i)}$, apply \eqref{eq:updated-edge-average} at $i$. Its hypothesis \eqref{eq:edge-average} now holds for every such $i$, including $j$. Since $B_{i+1}\le1/(1-a)=2/\varepsilon$ by \eqref{eq:scalar-caps},
\[
 z_f^+\le z_f^++z_g^+\le 2B_{i+1}\le4/\varepsilon .
\]
If $C_{v,c}^{(i)}$ is empty, \eqref{eq:conflict-weight-sum} gives $Q_f=0$, so \eqref{eq:update} gives $z_f^+=z_f^{(i)}\le4/\varepsilon$. Thus every updated weight satisfies this bound, and \eqref{eq:retained-weight} gives the same bound for each pair still available after the round. Induction gives the second bound in \eqref{eq:weight-bounds} for every pair available at the start of round $j+1$.
\end{proof}

For the product estimate, take
\begin{equation}\label{eq:product-threshold}
 L=\lceil n/\log^3 n\rceil .
\end{equation}

\begin{lemma}\label{lem:step}
Take $n$ sufficiently large. Suppose \eqref{eq:size} and \eqref{eq:degree} have held after $0,\ldots,j$ rounds, where $j<J$. From the vertex-color pairs available across all parts at the start of round $j+1$, one can choose a compatible set $S$ with the following properties. Giving $v$ color $c$ for each $(v,c)\in S$ preserves \eqref{eq:size} and \eqref{eq:degree} at $j+1$. In the resulting coloring, let $X$ be any set of uncolored vertices in one part and $Y$ any set of unused colors in that part. If $|X|,|Y|\ge L$, then
\begin{equation}\label{eq:product-step}
 z^{(j+1)}(X\times Y)\ge z^{(j)}(X\times Y)
 -\frac{E_{j+1}-E_j}{4}|X||Y|.
\end{equation}
\end{lemma}

By \eqref{eq:round-scale}, the two divisors in \eqref{eq:scaled-counts} change from $s_j^2n$ to $(1-p)^2s_j^2n$ and from $s_jn$ to $(1-p)s_jn$. Thus we compare the conflict count with $(1-p)^2R_{v,c}^{(j)}$ and the total weight at a vertex or color with $(1-p)z^{(j)}(H_j)$. For a product, \eqref{eq:product-step} bounds the loss from $z^{(j)}(X\times Y)$. To prove Lemma~\ref{lem:step}, we use Lemma~\ref{lem:simultaneous} to choose one compatible set of pairs satisfying all three estimates. We give a separate proof of Lemma~\ref{lem:simultaneous} in Section~\ref{sec:one-round-proof}.

\begin{lemma}\label{lem:simultaneous}
Suppose \eqref{eq:size} and \eqref{eq:degree} have held after $0,\ldots,j$ rounds, where $j<J$. At the start of round $j+1$, take an independent indicator $I_f$ for each available pair $f$ across all parts, with $\Prob(I_f=1)=\pi_f$ as in \eqref{eq:selection-probability}. The random set for this round is
\begin{equation}\label{eq:round-selection}
 S=\{f\mid f\text{ is available at the start of round }j+1\text{ and }I_f=1\}.
\end{equation}
For all sufficiently large $n$, with positive probability $S$ is compatible and satisfies
\begin{equation}\label{eq:simultaneous}
\begin{aligned}
 Z(S)&\le(1-p)^2R_{v,c}^{(j)}+13pE_js_j^2n &&\text{for the conflict count at }(v,c),\\
 |Z(S)-(1-p)z^{(j)}(H_j)|&\le13pE_js_jn &&\text{for the weight at a vertex or color},\\
 Z(S)&\ge z^{(j)}(X\times Y)-13pE_j|X||Y| &&\text{for the weight on }X\times Y.
\end{aligned}
\end{equation}
These bounds hold together for all available pairs, all uncolored vertices and unused colors in their parts, and all products of such vertices and colors in one part with $|X|,|Y|\ge L$ at the start of the round.
\end{lemma}

\begin{proof}[Proof of Lemma~\ref{lem:step}]
Fix a compatible set $S$ satisfying \eqref{eq:simultaneous}, whose existence follows from Lemma~\ref{lem:simultaneous}. For each count write $Z=Z(S)$. If $(v,c)$ remains available, then $R_{v,c}^{(j+1)}\le Z$ by \eqref{eq:conflict-after}. The first line of \eqref{eq:simultaneous} then gives
\begin{equation}\label{eq:conflict-step}
 R_{v,c}^{(j+1)}\le (1-p)^2 R_{v,c}^{(j)}+13pE_js_j^2n .
\end{equation}
By \eqref{eq:round-scale}, $s_{j+1}^2n=(1-p)^2s_j^2n$. After division by $s_{j+1}^2n$, the two terms on the right of \eqref{eq:conflict-step} become $R_{v,c}^{(j)}/(s_j^2n)$ and $13pE_j/(1-p)^2$, respectively. For $k=1,2$, we have $(1-p)^k\ge1/4$ since $p\le1/2$. Thus \eqref{eq:error-step} gives
\begin{equation}\label{eq:change-of-scale}
 \frac{13pE_j}{(1-p)^k}\le 52pE_j=E_{j+1}-E_j .
\end{equation}
The hypothesis \eqref{eq:size} at round $j$, in the first form of \eqref{eq:scaled-counts}, bounds the first term. Applying this hypothesis and then \eqref{eq:change-of-scale} with $k=2$, we obtain
\[
 \frac{R_{v,c}^{(j+1)}}{s_{j+1}^2n}
 \le\frac{R_{v,c}^{(j)}}{s_j^2n}+\frac{13pE_j}{(1-p)^2}
 \le\frac{d_G(v)}n+E_j+52pE_j
 =\frac{d_G(v)}n+E_{j+1}.
\]
Multiplying by $s_{j+1}^2n$ gives \eqref{eq:size} after round $j+1$.

For a vertex still uncolored or a color still unused, \eqref{eq:one-after} gives $Z=z^{(j+1)}(H_{j+1})$. By \eqref{eq:round-scale}, $s_{j+1}n=(1-p)s_jn$. Adding and subtracting $(1-p)z^{(j)}(H_j)$ in the numerator gives
\[
 \frac{Z}{s_{j+1}n}-1
 =\frac{Z-(1-p)z^{(j)}(H_j)}{s_{j+1}n}
 +\left(\frac{z^{(j)}(H_j)}{s_jn}-1\right).
\]
The second line of \eqref{eq:simultaneous} bounds the first term in absolute value. The hypothesis \eqref{eq:degree} at round $j$ bounds the second. Thus the triangle inequality gives
\[
 \left|\frac{Z}{s_{j+1}n}-1\right|
 \le\frac{|Z-(1-p)z^{(j)}(H_j)|}{s_{j+1}n}
      +\left|\frac{z^{(j)}(H_j)}{s_jn}-1\right|
 \le\frac{13pE_j}{1-p}+E_j\le E_{j+1},
\]
where the last inequality uses \eqref{eq:change-of-scale} with $k=1$. Multiplying by $s_{j+1}n$ gives \eqref{eq:degree} after round $j+1$.

If $X$ is still uncolored and $Y$ is still unused at the end of the round, the vertices were uncolored and the colors unused at its start. Equation~\eqref{eq:product-after} then gives $Z=z^{(j+1)}(X\times Y)$. For $|X|,|Y|\ge L$, the third line of \eqref{eq:simultaneous} bounds the weight lost by $13pE_j|X||Y|$. By \eqref{eq:error-step}, $13pE_j=(E_{j+1}-E_j)/4$, giving \eqref{eq:product-step}.
\end{proof}

\subsection{Counting the remaining pairs}\label{sec:remaining-pairs}

\begin{proof}[Proof of Lemma~\ref{lem:partial}]
Take $n$ as in Lemma~\ref{lem:step}. We prove by induction on $j$, for $0\le j\le J$, that we can choose a compatible set of available pairs in each of the first $j$ rounds so that \eqref{eq:size} and \eqref{eq:degree} hold after each round and \eqref{eq:product-step} holds at each step.

At $j=0$, every pair is available and has weight one. Each neighbor of $v$ can receive $c$, and each $H_0$ has $n$ pairs. Hence
\begin{equation}\label{eq:initial-counts}
 R_{v,c}^{(0)}=d_G(v),\qquad z^{(0)}(H_0)=n .
\end{equation}
Substituting $s_0=1$ from \eqref{eq:round-scale} into \eqref{eq:size} and \eqref{eq:degree}, we see from \eqref{eq:initial-counts} that both bounds hold initially. At $j=0$ no round has been carried out, so there is no instance of \eqref{eq:product-step} to verify.

Suppose $0\le j<J$ and fix the sets of pairs used in the first $j$ rounds so that the induction hypothesis holds. For round $j+1$, Lemma~\ref{lem:step} gives a compatible set $S$ of pairs available in the current coloring. Assigning the colors in $S$ gives \eqref{eq:size} and \eqref{eq:degree} at $j+1$ and \eqref{eq:product-step} for every eligible $X,Y$. Thus by induction there is one sequence of $J$ rounds with \eqref{eq:size} and \eqref{eq:degree} at every stage and \eqref{eq:product-step} at every step. Each pair $f$ still available after round $J$ was available at its start. Apply Lemma~\ref{lem:weights} at $j=J-1$. By \eqref{eq:retained-weight} and \eqref{eq:weight-bounds},
\begin{equation}\label{eq:final-pair-weight}
 z_f^{(J)}=z_f^+\le F,\qquad F=4/\varepsilon .
\end{equation}

At this final state set $s=s_J$, $E=E_J$, and $m=ns_J$. Equation~\eqref{eq:stopping-scale} gives \eqref{eq:remaining-size}, and \eqref{eq:uniform-error} gives $E\le1/2$ for all sufficiently large $n$. In this partial coloring $R_{v,c}=R_{v,c}^{(J)}$. Apply \eqref{eq:size} at $j=J$, using $d_G(v)\le2n$ from \eqref{eq:max-degree} and $E_J\le1/2$. This gives
\[
 R_{v,c}^{(J)}\le s_J^2(d_G(v)+E_Jn)\le3s_J^2n=3m^2/n .
\]
This proves \eqref{eq:terminal-conflicts}. For \eqref{eq:terminal-count}, fix a part with $M>0$ uncolored vertices and sets $X,Y$ as in that estimate. Put $h=\min\{|X|,|Y|\}$ and let $b$ count the available pairs in $X\times Y$.

Take $H=P_v^{(J)}$ at an uncolored vertex $v$, or $H=P_{V,c}^{(J)}$ at a color $c$ unused in part $V$, as in \eqref{eq:weight-pair-set}. At $j=J$, \eqref{eq:degree} gives $z^{(J)}(H)\ge(1-E)m$. By \eqref{eq:final-pair-weight}, each of the $|H|$ terms in this sum is at most $F$. Thus
\begin{equation}\label{eq:terminal-weight}
 \frac m2\le(1-E)m\le z^{(J)}(H)=\sum_{f\in H}z_f^{(J)}\le F|H|.
\end{equation}
In $P_v^{(J)}$, the pairs are $(v,d)$, one for each color $d$ available at $v$. In $P_{V,c}^{(J)}$, the pairs are $(u,c)$, one for each vertex $u\in V$ that can receive $c$. Dividing \eqref{eq:terminal-weight} by $F$ therefore gives the two counts
\begin{equation}\label{eq:terminal-choices}
 |P_v^{(J)}|\ge\frac{m}{2F},\qquad |P_{V,c}^{(J)}|\ge\frac{m}{2F}.
\end{equation}
Since $M>0$, take an uncolored vertex $v$ in this part. Its available colors belong to the $M$ unused colors, so $M\ge |P_v^{(J)}|\ge m/(2F)$ by \eqref{eq:terminal-choices}.

If $h<L=\lceil n/\log^3 n\rceil$, the larger of $X,Y$ has size $M+1-h$. The number of unused colors or uncolored vertices it omits on that side is $M-(M+1-h)=h-1$. If $X$ is the smaller set, the first bound in \eqref{eq:terminal-choices} counts the colors available at each $v\in X$. At most $h-1$ of them lie outside $Y$. If $Y$ is smaller, the second bound counts the vertices that can receive each $c\in Y$, and at most $h-1$ lie outside $X$. By \eqref{eq:product-threshold} and \eqref{eq:remaining-size}, $L/m=O(1/\log n)$. For large $n$ we have $h-1<L\le m/(4F)$. Each pair has exactly one member on the smaller side, so summing over its $h$ members gives
\begin{equation}\label{eq:small-product}
 b\ge h\left(\frac m{2F}-(h-1)\right)
 \ge h\left(\frac m{2F}-\frac m{4F}\right)=\frac{hm}{4F}.
\end{equation}

Suppose $h\ge L$ and put $U=|X||Y|$. Every vertex of $X$ was uncolored and every color of $Y$ was unused in this part after each earlier round, since a color once assigned is kept. Thus \eqref{eq:product-step} applies to these same two sets at every step. Write $W_j=z^{(j)}(X\times Y)$. Since all $U$ pairs initially had weight one, $W_0=U$. Summing \eqref{eq:product-step} over the rounds gives
\[
 U-W_J=\sum_{j=0}^{J-1}(W_j-W_{j+1})
 \le\frac{U}{4}\sum_{j=0}^{J-1}(E_{j+1}-E_j)
 =\frac{U}{4}(E_J-E_0).
\]
Since $0\le E_J-E_0\le E_J\le1/2$ by \eqref{eq:uniform-error} for large $n$, we obtain $W_J\ge(1-(E_J-E_0)/4)U\ge U/2$. By \eqref{eq:final-pair-weight} the $b$ available pairs contribute at most $Fb$, so $Fb\ge W_J\ge U/2$. The larger side has size at least $(|X|+|Y|)/2=(M+1)/2$. Since $M\ge m/(2F)$ by \eqref{eq:terminal-choices}, this size is at least $m/(4F)$. Since $|X||Y|=h\max\{|X|,|Y|\}$, it follows that
\begin{equation}\label{eq:large-product}
 b\ge\frac{|X||Y|}{2F}
 =\frac{h}{2F}\max\{|X|,|Y|\}
 \ge\frac{h}{2F}\frac{m}{4F}=\frac{hm}{8F^2}.
\end{equation}
Since $F\ge1$, \eqref{eq:small-product} and \eqref{eq:large-product} both give $b\ge mh/(8F^2)$. By \eqref{eq:final-pair-weight}, $F=4/\varepsilon$, so we have $1/(8F^2)=\varepsilon^2/128=\eta$. This proves \eqref{eq:terminal-count} and completes the construction.
\end{proof}

\subsection{Choosing compatible pairs}\label{sec:one-round-proof}

Fix the state after $j<J$ rounds under the hypotheses of Lemma~\ref{lem:simultaneous}. For each available pair $f=(v,c)$, its positive weight is one term of $z(P_v)$. By \eqref{eq:selection-probability} and \eqref{eq:degree},
\begin{equation}\label{eq:round-probability-bound}
 0<\pi_f=\frac{p z_f}{s_jn}\le\frac{p z(P_v)}{s_jn}\le p(1+E_j)<\frac12
\end{equation}
for large $n$, since $p=n^{-1/3}$ by \eqref{eq:round-scale} and $E_j=o(1)$ uniformly by \eqref{eq:uniform-error}. Choose $S$ according to \eqref{eq:round-selection}.

Consider one of the three counts in \eqref{eq:count-sum}. The term for $f$ equals $b_f$ when $S\cap A_f=\varnothing$ and is zero otherwise. Taking expectations under the independent choices gives
\begin{equation}\label{eq:count-expectation}
 \E Z(S)=\sum_f b_f\,\Prob(S\cap A_f=\varnothing).
\end{equation}
Write $s=s_j$ and $E=E_j$.

\begin{lemma}\label{lem:means}
For the three counts in Lemma~\ref{lem:simultaneous},
\begin{equation}\label{eq:mean-constant}
\begin{aligned}
 \E Z(S)&\le (1-p)^2 R_{v,c}^{(j)}+12pEs^2n &&\text{for the conflict count},\\
 |\E Z(S)-(1-p)z^{(j)}(H_j)|&\le12pEsn &&\text{for the weight at a vertex or color},\\
 \E Z(S)&\ge z^{(j)}(X\times Y)-12pE|X||Y| &&\text{for the weight on }X\times Y.
\end{aligned}
\end{equation}
\end{lemma}
\begin{proof}
To estimate the probabilities in \eqref{eq:count-expectation}, let $P_0(A)=\Prob(S\cap A=\varnothing)$ for a set $A$ of available pairs. By \eqref{eq:selection}, the expected number selected in $A$ is
\begin{equation}\label{eq:round-mass}
 \mu(A)=\sum_{h\in A}\pi_h=p\,x(A).
\end{equation}
The union bound gives $P_0(A)\ge 1-\mu(A)$. Independence gives the product below, and $1-\pi_h\le e^{-\pi_h}$ bounds each factor.
\begin{equation}\label{eq:none-selected}
 1-\mu(A)\le P_0(A)=\prod_{h\in A}(1-\pi_h)\le e^{-\mu(A)} .
\end{equation}

For the conflict count, \eqref{eq:conflict-sum} gives one term of weight one for each $f=(u,c)\in C_{v,c}^{(j)}$. The sets $P_u$ and $P_{U_f,c}$ in its union $A_f$ share only $f$. By \eqref{eq:update}, \eqref{eq:weight-bounds}, \eqref{eq:stopping-scale}, and \eqref{eq:uniform-error},
\[
 x_f=\frac{z_f}{sn}\le\frac{8\log^2 n}{\varepsilon n}\le p^{1/4}\le E .
\]
Each of the two sets has normalized weight at least $1-E$ by \eqref{eq:degree}. Hence $x(A_f)=x(P_u)+x(P_{U_f,c})-x_f\ge2-3E$. Put $q=p(2-3E)$, so $0\le q\le2p$ for large $n$. Equations~\eqref{eq:round-mass} and \eqref{eq:none-selected} give
\[
 P_0(A_f)\le e^{-q}\le 1-q+q^2/2
 \le 1-2p+3pE+2p^2=(1-p)^2+3pE+p^2 .
\]
Since $d_G(v)\le2n$ by \eqref{eq:max-degree} and $E\le1$, \eqref{eq:size} gives
\begin{equation}\label{eq:conflict-terms}
 R_{v,c}^{(j)}\le(2+E)s^2n\le3s^2n .
\end{equation}
Summing over these pairs gives an excess over $(1-p)^2R_{v,c}^{(j)}$ of at most $3s^2n(3pE+p^2)\le12pEs^2n$, since $p\le E$.

For both weight counts, \eqref{eq:one-sum} and \eqref{eq:product-sum} give $b_f=z_f^+$. For $f=(u,d)$, write $C=C_{u,d}^{(j)}$ and $T=A_f\setminus C$. The choices in $C$ lie outside the part of $u$, and those in $T$ lie in that part. Put $y=\mu(C)=pQ_f$ by \eqref{eq:round-mass} and \eqref{eq:conflict-weight-sum}. By \eqref{eq:update} and independence, the expected contribution of $f$ is
\begin{equation}\label{eq:weight-factors}
 z_f^+P_0(A_f)=z_f(1+y)P_0(C)P_0(T).
\end{equation}
Now \eqref{eq:none-selected} gives $1-y\le P_0(C)\le e^{-y}$. Since $1+y\le e^y$ and $Q_f\le5$ by \eqref{eq:weight-bounds}, we obtain
\begin{equation}\label{eq:outside-factor}
 1-25p^2\le 1-y^2\le(1+y)P_0(C)\le1 .
\end{equation}

In a product $X\times Y$, $T=\varnothing$ by \eqref{eq:product-sum}. Thus \eqref{eq:weight-factors} and \eqref{eq:outside-factor} give at least $(1-25p^2)z_f$ for each term. There are at most $|X||Y|$ terms, each with $z_f\le4/\varepsilon$ by \eqref{eq:update} and \eqref{eq:weight-bounds}. The total loss is at most $25p^2(4/\varepsilon)|X||Y|\le12pE|X||Y|$ for large $n$, since $p/E\le p^{3/4}$ by \eqref{eq:uniform-error}.

At a fixed vertex $v$, $T=P_{V,d}$ for $f=(v,d)$. At a fixed color $c$ in $V$, $T=P_u$ for $f=(u,c)$, by \eqref{eq:one-sum}. In each case \eqref{eq:degree} gives $|x(T)-1|\le E$. Put $t=\mu(T)=p x(T)\le2p$. By \eqref{eq:none-selected},
\[
 1-t\le P_0(T)\le e^{-t}\le1-t+t^2/2,
 \qquad |P_0(T)-(1-p)|\le |t-p|+t^2/2\le pE+2p^2 .
\]
By \eqref{eq:outside-factor}, multiplying $P_0(T)\le1$ by $(1+y)P_0(C)$ changes it by at most $25p^2$. Thus \eqref{eq:weight-factors} differs from $(1-p)z_f$ by at most $(pE+27p^2)z_f$. Sum over $H_j$. By \eqref{eq:degree}, its weight is at most $(1+E)sn\le2sn$. The total difference is at most $2sn(pE+27p^2)\le12pEsn$ for large $n$, again by \eqref{eq:uniform-error}.
\end{proof}

Warnke's bounded differences inequality for independent binary choices \cite[Corollary~6]{Warnke} gives the following bound.

\begin{lemma}\label{lem:binary-tail}
Let $Z$ be a function of independent binary choices, where choice $h$ has probability $\pi_h$ of being selected. Suppose changing only choice $h$ changes $Z$ by at most $a_h$. If $K>0$ bounds every $a_h$, then for $t>0$,
\[
 \Prob(|Z-\E Z|>t)\le
 2\exp\left(-\frac{t^2}{2\sum_h\pi_h(1-\pi_h)a_h^2+2Kt/3}\right).
\]
\end{lemma}

The two tails correspond to the upper tails of $Z$ and $-Z$. Adding their bounds gives the factor two in Lemma~\ref{lem:binary-tail}.

We next bound the probability that a count differs from its expectation. In \eqref{eq:mean-constant} the three error bounds are $12pE$ times $s^2n$, $sn$, and $|X||Y|$, respectively. For the count under consideration, write
\begin{equation}\label{eq:count-scales}
 U=\begin{cases}
 s^2n &\text{for the conflict count at }(v,c),\\
 sn &\text{for the total weight at a vertex or color},\\
 |X||Y| &\text{for the weight on }X\times Y .
 \end{cases}
\end{equation}
We bound the probability of a deviation greater than $p^{5/4}U$ and the total selection probability of the pairs on which this deviation depends.

\begin{lemma}\label{lem:one-count}
For each count in Lemma~\ref{lem:simultaneous}, let $D=\bigcup_f A_f$. There is a constant $c>0$, depending only on $\varepsilon$, such that
\begin{equation}\label{eq:one-count}
 \mu(D)=O(pU),\qquad
 \Prob\bigl(|Z(S)-\E Z(S)|>p^{5/4}U\bigr)\le2e^{-c n^{-5/8}U}.
\end{equation}
\end{lemma}
\begin{proof}
Fix one count in \eqref{eq:count-sum}. Changing the choice of $h$ affects only terms with $h\in A_f$, each by at most $b_f$. Thus the change in $Z$ is at most
\begin{equation}\label{eq:choice-change}
 a_h=\sum_{f:\,h\in A_f} b_f .
\end{equation}
Put $F=4/\varepsilon$. There are at most $3U$ terms for conflicts by \eqref{eq:conflict-terms} and at most $U=|X||Y|$ for a product by \eqref{eq:count-scales}. At a vertex or color, every available pair has $z_f\ge1$, since weights start at one and increase by \eqref{eq:update}. Thus the number of terms is at most $z^{(j)}(H_j)\le2U$ by \eqref{eq:degree}. In all three counts $1\le b_f\le F$ by \eqref{eq:conflict-sum}, \eqref{eq:one-sum}, \eqref{eq:product-sum}, and \eqref{eq:weight-bounds}. Hence $\sum_f b_f\le3FU$. 

Fix one choice $h=(w,d)$ in part $V$. In the conflict count at $(v,c)$, \eqref{eq:conflict-sum} places $h$ in $P_u$ only for $u=w$. It can belong to $P_{U_f,c}$ only if $d=c$ and $U_f=V$. There are at most $n^{1/8}$ neighbors of $v$ in $V$, so at most $1+\lceil n^{1/8}\rceil$ terms depend on $h$. For a weight count in another part, \eqref{eq:one-sum} and \eqref{eq:product-sum} allow only terms for neighbors of $w$ in that part with color $d$, again at most $n^{1/8}$. Within $V$, only the pair with color $d$ at the fixed vertex, or the pair with vertex $w$ at the fixed color, can be affected. A product in $V$ uses no choice in $V$.

By \eqref{eq:choice-change} and $b_f\le F$, it follows that $a_h\le K=F(1+\lceil n^{1/8}\rceil)$. For $h\in D$ we have $a_h\ge1$, since $b_f\ge1$. 

To bound $\mu(D)$, consider a term indexed by $f=(v,c)$ in part $V$. In each of \eqref{eq:conflict-sum}, \eqref{eq:one-sum}, and \eqref{eq:product-sum}, its set $A_f$ is contained in $P_v\cup P_{V,c}\cup C_{v,c}^{(j)}$. By \eqref{eq:degree}, $x(P_v)$ and $x(P_{V,c})$ are at most $1+E$. By \eqref{eq:conflict-weight-sum} and \eqref{eq:weight-bounds}, $x(C_{v,c}^{(j)})=Q_f\le5$. Thus \eqref{eq:round-mass} gives
\begin{equation}\label{eq:union-prob}
 \mu(P_v\cup P_{V,c}\cup C_{v,c}^{(j)})
 \le p\bigl(x(P_v)+x(P_{V,c})+Q_f\bigr)
 \le p\bigl(2(1+E)+5\bigr)\le9p .
\end{equation}
In particular, $\mu(A_f)\le9p$. Summing \eqref{eq:choice-change} with weights $\pi_h$ and then summing first over $f$ gives
\begin{equation}\label{eq:sum-changes}
 \mu(D)\le\sum_h\pi_h a_h=\sum_f b_f\mu(A_f)\le9p\sum_f b_f\le27FpU .
\end{equation}
The choices in \eqref{eq:selection-probability} are independent. Apply Lemma~\ref{lem:binary-tail} to $Z(S)$ with the bounds \eqref{eq:choice-change} and $t=p^{5/4}U\le pU$. By \eqref{eq:sum-changes},
\[
 \sum_h\pi_h(1-\pi_h)a_h^2\le K\sum_h\pi_h a_h\le27FKpU .
\]
The denominator in the tail bound is therefore at most $(54F+2/3)KpU$. Since $K=O_\varepsilon(n^{1/8})$ and $p=n^{-1/3}$ by \eqref{eq:round-scale}, its exponent in absolute value is at least a constant times
\[
 \frac{t^2}{n^{1/8}pU}=\frac{p^{3/2}U}{n^{1/8}}=n^{-5/8}U .
\]
This proves \eqref{eq:one-count}.
\end{proof}

To meet all the count bounds with one compatible selection, we use the Lov\'asz local lemma in the form stated in \cite[Theorem~1.1]{MT}.

\begin{lemma}\label{lem:local}
Let a graph on a finite family of events have neighbor sets $\Gamma(B)$. Suppose each event $B$ is independent of the family of events outside $\Gamma(B)\cup\{B\}$ jointly. If there are numbers $0<x_B<1$ such that
\[
 \Prob(B)\le x_B\prod_{C\in\Gamma(B)}(1-x_C)
 \qquad\text{for every }B,
\]
then with positive probability none of the events occurs.
\end{lemma}

\begin{lemma}\label{lem:avoid}
Let the random choices be independent. For each event $B$ in a finite family, let $D_B$ be a nonempty set of choices that determine $B$. Assign a number $0<w_h\le1/2$ to each choice. If for every $h$,
\begin{equation}\label{eq:choice-local}
 \sum_{B:\,h\in D_B}\Prob(B)\exp\left(2\sum_{k\in D_B}w_k\right)\le w_h ,
\end{equation}
then with positive probability none of the events occurs.
\end{lemma}
\begin{proof}
Discard events of probability zero. Give $B$ the number $x_B=\Prob(B)\exp(2\sum_{h\in D_B}w_h)$. Since $D_B\ne\varnothing$, \eqref{eq:choice-local} gives $0<x_B\le1/2$. Join events whose sets share a choice. Independence of the choices makes each event independent of its nonneighbors jointly. Summing \eqref{eq:choice-local} over $h\in D_B$ counts each neighbor at least once, so $\sum_{C\in\Gamma(B)}x_C\le\sum_{h\in D_B}w_h$. Using $1-x\ge e^{-2x}$ for $0\le x\le1/2$, we obtain
\[
 x_B\prod_{C\in\Gamma(B)}(1-x_C)
 \ge x_B\exp\left(-2\sum_{h\in D_B}w_h\right)=\Prob(B).
\]
Lemma~\ref{lem:local} now gives the conclusion.
\end{proof}

We use Lemma~\ref{lem:avoid} twice for independent pair selections. Suppose each selection has probability $0<\pi_h\le1/2$ and the sum of the probabilities of the forbidden partners of each $h$ is at most $\rho>0$, where $\rho=o(1)$. Take $w_h=4\rho\pi_h$, so $w_h\le1/2$ for large $n$. A forbidden pair $h,k$ is selected with probability $\pi_h\pi_k$. Since $\pi_h+\pi_k\le1$, its exponential factor in \eqref{eq:choice-local} is at most $e^{8\rho}\le2$. The forbidden pairs containing $h$ therefore contribute at most $2\pi_h\sum_{k:\,\{h,k\}\ {\rm forbidden}}\pi_k\le2\rho\pi_h$. Let $\mathcal B$ be the family of all other bad events. It suffices to show
\begin{equation}\label{eq:pair-local}
 \sum_{\substack{B\in\mathcal B\\ h\in D_B}}\Prob(B)e^{8\rho\mu(D_B)}\le 2\rho\pi_h
 \qquad\text{for each choice }h,
\end{equation}
where $\mu(D_B)=\sum_{k\in D_B}\pi_k$. The two contributions then sum to at most $4\rho\pi_h=w_h$, as required by \eqref{eq:choice-local}.

\begin{proof}[Proof of Lemma~\ref{lem:simultaneous}]
We must avoid two kinds of events. The first occurs when two incompatible pairs are both selected. The second occurs when a count satisfies $|Z(S)-\E Z(S)|>p^{5/4}U$. For $h=(v,c)$ in part $V$, all pairs incompatible with $h$ lie in $P_v\cup P_{V,c}\cup C_{v,c}^{(j)}$. Their selection probabilities therefore sum to at most $9p$ by \eqref{eq:union-prob}. Together with \eqref{eq:round-probability-bound}, this allows us to apply \eqref{eq:pair-local} with $\rho=9p$. It remains to bound the contribution of the count events. Each such event $B$ is determined by $D_B=\bigcup_f A_f$. A count with $D_B=\varnothing$ is constant and satisfies its bound. Take $\mathcal B$ to consist of the deviation events for counts with $D_B\ne\varnothing$. For each such count \eqref{eq:one-count} gives $8\rho\mu(D_B)=O(p^2 U)$. Since $p^2=n^{-2/3}=o(n^{-5/8})$, we get, for large $n$,
\begin{equation}\label{eq:count-local}
 \Prob(B)e^{8\rho\mu(D_B)}
 \le 2\exp(-c n^{-5/8}U+8\rho\mu(D_B))
 \le 2\exp\bigl(-(c/2)n^{-5/8}U\bigr).
\end{equation}

Fix a choice $h$ in part $V$. By \eqref{eq:conflict-sum}, \eqref{eq:one-sum}, and \eqref{eq:product-sum}, a count using $h$ is measured in $V$ or in a part joined to $V$ by an edge. There are at most $1+2n^2$ such parts, since $V$ has $n$ vertices of degree at most $2n$ by \eqref{eq:max-degree}. Each part has at most $n^2+2n$ counts at pairs, vertices, or colors. For these counts \eqref{eq:count-scales} gives $U=s_j^2n$ or $s_jn$. For $j<J$, \eqref{eq:round-scale} and \eqref{eq:stopping-scale} give $s_j\ge s_{J-1}=s_J/(1-p)>1/\log^2 n$. Hence $U\ge n/\log^4 n$. There are at most $4^n$ choices of $X,Y$ in the part. For the products in Lemma~\ref{lem:simultaneous}, both sides have size at least $L$, so \eqref{eq:product-threshold} gives $U\ge L^2\ge n^2/\log^6 n$. Summing \eqref{eq:count-local} gives
\[
 \sum_{\substack{B\in\mathcal B\\ h\in D_B}}\Prob(B)e^{8\rho\mu(D_B)}
 \le 2(1+2n^2)\left[(n^2+2n)e^{-c n^{3/8}/(2\log^4 n)}
                  +4^n e^{-c n^{11/8}/(2\log^6 n)}\right]=o(n^{-2}).
\]
The two exponents in absolute value grow faster than $\log n$ and $n$, respectively. By \eqref{eq:update}, each available weight is at least its initial value one. Thus \eqref{eq:selection-probability} gives $\pi_h\ge p/n$, and $2\rho\pi_h\ge18p^2/n=18n^{-5/3}$. This verifies \eqref{eq:pair-local}. By Lemma~\ref{lem:avoid}, with positive probability $S$ is compatible and every count differs from its expectation by at most $p^{5/4}U$. By \eqref{eq:mean-constant} and \eqref{eq:count-scales}, the total allowance in each required direction is
\[
 12pEU+p^{5/4}U\le13pEU,
\]
since $p^{1/4}\le E$ by \eqref{eq:uniform-error}. This proves \eqref{eq:simultaneous}.
\end{proof}

\section{Selecting pairs to complete the coloring}\label{sec:completion}

\begin{proof}[Proof of Lemma~\ref{lem:hall-select}]
Select each available pair independently with probability
\begin{equation}\label{eq:final-probability}
 \lambda=K_0\log n/m,\qquad K_0=200/\eta .
\end{equation} We forbid two pairs that assign the same color to adjacent vertices. Pairs in the same part may share a vertex or color, as allowed in Lemma~\ref{lem:hall-select}.

By \eqref{eq:final-probability} and \eqref{eq:remaining-size}, $\lambda\le2K_0\log^3 n/n<1/2$ for large $n$. Each pair has at most $3m^2/n$ forbidden partners by \eqref{eq:terminal-conflicts}. The sum of their selection probabilities is at most
\begin{equation}\label{eq:final-partner-sum}
 \rho=\lambda\,3m^2/n=3K_0(m/n)\log n\le3K_0/\log n=o(1).
\end{equation}
For each product $X\times Y$ in \eqref{eq:hall-product}, let $T$ be its set of available pairs and $B$ the event $S\cap T=\varnothing$, where $S$ is the set selected. Here $\mathcal B$ in \eqref{eq:pair-local} consists of these product events. Write $k=\min\{|X|,|Y|\}\ge1$. Equation~\eqref{eq:terminal-count} gives $|T|\ge\eta mk$. Since $D_B=T$, we have $\mu(T)=\lambda|T|$. Independence and $8\rho\le1/2$ for large $n$ by \eqref{eq:final-partner-sum} give
\begin{equation}\label{eq:hall-event-bounds}
 \Prob(B)e^{8\rho\mu(T)}
 =(1-\lambda)^{|T|}e^{8\rho\lambda|T|}
 \le e^{-\lambda|T|/2}
 \le e^{-\lambda\eta mk/2}=n^{-100k},
\end{equation}
where the last equality uses \eqref{eq:final-probability}.

Fix an available pair $h$ in part $V$. Every product whose set $T$ contains $h$ lies in $V$. Suppose $V$ has $M$ uncolored vertices and hence $M$ unused colors. To count products with $\min\{|X|,|Y|\}=k$, first choose which side has size $k$, then choose its $k$ members. The other side has $M+1-k$ members and is determined by the $k-1$ members it omits. This gives at most $2\binom Mk\binom M{k-1}\le 2n^{2k}$ products. When the sides have the same size, counting either side first only increases this upper bound. Summing \eqref{eq:hall-event-bounds} gives
\[
 \sum_{\substack{B\in\mathcal B\\ h\in D_B}}\Prob(B)e^{8\rho\mu(D_B)}
 \le 2\sum_{k\ge1}n^{-98k}=\frac{2n^{-98}}{1-n^{-98}} .
\]
By \eqref{eq:final-probability} and \eqref{eq:final-partner-sum}, $2\rho\pi_h=6\lambda^2m^2/n=6K_0^2\log^2 n/n$, which exceeds this sum for large $n$. Hence \eqref{eq:pair-local} holds. Lemma~\ref{lem:avoid} gives one set meeting all the products and containing no forbidden pair, as required.
\end{proof}

\section{Reducing the local degree}\label{sec:reduce}

We divide each part into two groups whose sizes differ by at most one. The first groups induce one graph and the second groups induce another. Chakraborti and Tran use equal halves to control the maximum and local degrees in \cite[Lemma~6.2]{CT}. We bound the change in each vertex degree in one division. Adding the two bounds at the ends of a surviving edge then preserves the degree sum needed for \eqref{eq:ore}.

Fix $0<\varepsilon<1$ and choose a large integer $M$ with $M^{-1/32}\le\varepsilon/2$. Put $\alpha=1/32$ and $\nu=M^{-7/8}/8$. In a graph with parts of size $S$, write $d_S(v)$ for the degree of $v$ and $d_S(v,V)$ for the number of its neighbors in part $V$. The first bound below is required on each edge of the current graph. The second is required for every vertex $v$ and part $V$.
\begin{equation}\label{eq:division-invariants}
 \frac{d_S(u)+d_S(v)}{2S}\le 1-\varepsilon+S^{-\alpha},
 \qquad \frac{d_S(v,V)}{S}\le \nu(1+S^{-\alpha}).
\end{equation}

\begin{lemma}\label{lem:halve}
For all sufficiently large $M$, suppose every part of $G$ has size $S>2M$
and $G$ satisfies \eqref{eq:division-invariants}.
Put $T_1=\lfloor S/2\rfloor$ and $T_2=\lceil S/2\rceil$.
Each part $V$ can be partitioned into sets $V_1$ and $V_2$ of sizes
$T_1$ and $T_2$, respectively, so that the following holds for each
$i\in\{1,2\}$. Let $G_i$ be the graph induced by the union of the sets
$V_i$ over all parts $V$. Then $G_i$ satisfies
\eqref{eq:division-invariants} with $S$ replaced by $T_i$ and all
degrees taken in $G_i$.
\end{lemma}

\begin{proof}
In each part $V$, choose $V_1$ uniformly among the subsets of size
$T_1=\lfloor S/2\rfloor$, and let $V_2=V\setminus V_1$. Make these
choices independently across parts. Fix $i\in\{1,2\}$ and write
$T=T_i$. In each part $V$, the set $V_i$ is a uniform subset of size
$T$. Thus each vertex belongs to the chosen group in its part with
probability $T/S$.

Fix a vertex $v$. Let $X$ be the number of neighbors of $v$ in the
union of the chosen groups. For each part $V$, let $X_V$ be the
number of neighbors of $v$ in $V_i$. By linearity of expectation,
\[
 \E X=\frac{T}{S}d_S(v),
 \qquad
 \E X_V=\frac{T}{S}d_S(v,V).
\]
If $v$ has a neighbor $u$, then \eqref{eq:division-invariants} and
$S^{-\alpha}\le\varepsilon/2$ give
\[
 d_S(v)\le d_S(u)+d_S(v)
 \le 2S(1-\varepsilon+S^{-\alpha})\le 2S.
\]
The same bound holds if $v$ is isolated. For each part $V$, the
second inequality in \eqref{eq:division-invariants} gives
$d_S(v,V)\le \nu S(1+S^{-\alpha})\le 2\nu S$. Hence
\[
 \E X\le 2T,
 \qquad
 \E X_V\le 2\nu T.
\]

When the part size decreases from $S$ to $T$, the upper bound on the
normalized degree sum in \eqref{eq:division-invariants} increases by
$T^{-\alpha}-S^{-\alpha}$. It suffices to allow this increase in the
normalized degree at each end of an edge. For the local degree, the
allowed increase is $\nu(T^{-\alpha}-S^{-\alpha})$. Since
$\E X/T=d_S(v)/S$ and $\E X_V/T=d_S(v,V)/S$, the corresponding
allowances above the two expectations are $t$ and $\nu t$, where
\begin{equation}\label{eq:division-gap}
 t=T(T^{-\alpha}-S^{-\alpha})
   =T^{1-\alpha}\bigl(1-(T/S)^\alpha\bigr).
\end{equation}
Both group sizes satisfy $S/3\le T\le 2S/3$. Thus, with
$c=1-(2/3)^\alpha>0$, we have
\[
 cT^{1-\alpha}\le t\le T.
\]

We now bound the probability that either count exceeds its allowance.
Let $A$ be a fixed set of $d$ neighbors of $v$, and let $Y$ count
the members of $A$ in the chosen groups. Thus $\mu=\E Y=dT/S$.
For $a\le T$ specified vertices in a single part, the probability
that all of them lie in its chosen group is
\[
 \prod_{\ell=0}^{a-1}\frac{T-\ell}{S-\ell}
 \le \left(\frac{T}{S}\right)^a.
\]
For $a>T$ the probability is zero. The choices in different parts
are independent, so any $k$ distinct members of $A$ all lie in the
chosen groups with probability at most $(T/S)^k$.

Fix $h>0$ and put $k=\lceil h/2\rceil$. Let $N_k$ count the ordered
lists of $k$ distinct members of $A$ that lie in the chosen groups.
There are at most $d^k$ ordered lists to consider, so
\[
 \E N_k\le d^k(T/S)^k=\mu^k.
\]
On the event $Y>\mu+h$, the number of choices for the last entry of
such a list is
\[
 Y-k+1>\mu+h-(k-1)>\mu+h/2.
\]
Each earlier entry has at least as many choices. Hence
$N_k\ge(\mu+h/2)^k$ on this event. Taking expectations and dividing
by $(\mu+h/2)^k$ gives
\begin{equation}\label{eq:division-tail}
 \Prob(Y>\mu+h)
 \le \left(\frac{\mu}{\mu+h/2}\right)^k
 =\left(1-\frac{h}{2\mu+h}\right)^k
 \le \exp\left(-\frac{h^2}{2(2\mu+h)}\right),
\end{equation}
where the last inequality uses $1-x\le e^{-x}$ and $k\ge h/2$.

For $X$, take $A$ to be the full neighborhood of $v$ and $h=t$.
Then $2\E X+t\le 5T$. For $X_V$, take $A$ to be the neighbors of
$v$ in $V$ and $h=\nu t$. Then $2\E X_V+\nu t\le 5\nu T$.
Substituting these bounds into \eqref{eq:division-tail} gives
\[
\begin{aligned}
 \Prob(X>\E X+t)
 &\le \exp\left(-\frac{t^2}{10T}\right)
 \le \exp\left(-\frac{c^2T^{1-2\alpha}}{10}\right),\\
 \Prob(X_V>\E X_V+\nu t)
 &\le \exp\left(-\frac{(\nu t)^2}{10\nu T}\right)
 \le \exp\left(-\frac{c^2\nu T^{1-2\alpha}}{10}\right).
\end{aligned}
\]
Since $\nu\le 1$, the second upper bound applies to both probabilities.
Moreover, $T\ge M$, $\nu=M^{-7/8}/8$, and $\alpha=1/32$, so
\[
 \nu T^{1-2\alpha}
 \ge \frac18 T^{1-2\alpha-7/8}
 =\frac18 T^{1/16}.
\]
As $T\ge S/3$, each probability is at most
$\exp(-c^2(S/3)^{1/16}/80)$.

We apply Lemma~\ref{lem:avoid} to the independent divisions of the
parts. For every vertex and each of the two groups, take as bad
events $X>\E X+t$ and $X_V>\E X_V+\nu t$ for each part $V$,
using the value of $t$ in \eqref{eq:division-gap} for that group.
A count with no neighbors is always zero, so its event can be omitted.
For each remaining event $B$, let $D_B$ consist of the parts
containing the neighbors in its count. Only the divisions of these
parts determine $B$. There are at most $d_S(v)\le 2S$ such parts.

Fix a part $H$. The number of vertices with a neighbor in $H$ is
at most $\sum_{u\in H}d_S(u)\le 2S^2$. For each such vertex and
each of the two groups, the division of $H$ enters at most two
counts, namely the total neighbor count and the count in $H$.
Thus at most $2S^2\cdot 2\cdot 2=8S^2$ events $B$ have $H\in D_B$.
Give each part weight $w=1/(2S)$. Since $w|D_B|\le 1$, we obtain
\[
 \sum_{B:\,H\in D_B}\Prob(B)e^{2w|D_B|}
 \le 8S^2e^2\exp\left(-\frac{c^2(S/3)^{1/16}}{80}\right)
 \le \frac{1}{2S}=w
\]
for sufficiently large $S$, since $S^{1/16}/\log S\to\infty$.
This verifies \eqref{eq:choice-local} for every part $H$.
Lemma~\ref{lem:avoid} therefore gives a division in which none of
the bad events occurs.

Fix $i\in\{1,2\}$, write $T=T_i$, and take $v\in V(G_i)$.
Now $X=d_{G_i}(v)$, and $X_V=d_{G_i}(v,V_i)$ for every original
part $V$. Dividing $X\le\E X+t$ and $X_V\le\E X_V+\nu t$ by $T$
and using \eqref{eq:division-gap}, we obtain
\begin{equation}\label{eq:division-count}
\begin{aligned}
 \frac{d_{G_i}(v)}{T}
 &\le \frac{d_S(v)}{S}+T^{-\alpha}-S^{-\alpha},\\
 \frac{d_{G_i}(v,V_i)}{T}
 &\le \frac{d_S(v,V)}{S}+\nu(T^{-\alpha}-S^{-\alpha}).
\end{aligned}
\end{equation}
For an edge $uv$ of $G_i$, apply the first line of
\eqref{eq:division-count} at $u$ and $v$ and take the average.
Since $uv$ is also an edge of $G$, \eqref{eq:division-invariants}
at size $S$ gives
\[
 \frac{d_{G_i}(u)+d_{G_i}(v)}{2T}
 \le \frac{d_S(u)+d_S(v)}{2S}+T^{-\alpha}-S^{-\alpha}
 \le 1-\varepsilon+T^{-\alpha}.
\]
For each vertex $v$ of $G_i$ and each part $V_i$, the second line
of \eqref{eq:division-count} and the local degree bound at size $S$
give
\[
 \frac{d_{G_i}(v,V_i)}{T}
 \le \nu(1+S^{-\alpha})+\nu(T^{-\alpha}-S^{-\alpha})
 =\nu(1+T^{-\alpha}).
\]
Thus both inequalities in \eqref{eq:division-invariants} hold in
each $G_i$ at its own part size $T_i$.
\end{proof}

\begin{proof}[Proof of Theorem~\ref{th:main}]
Fix $0<\varepsilon<1$ and put $\alpha=1/32$. Choose an integer $M$
large enough that $M^{-\alpha}\le\varepsilon/2$,
Lemma~\ref{lem:halve} applies, and Theorem~\ref{th:small-local}
applies to all part sizes at least $M$ with $\varepsilon/2$ in place
of $\varepsilon$. Set $n_0=M$ and $\nu=M^{-7/8}/8$.

Let $G$ satisfy the hypotheses of Theorem~\ref{th:main}, with parts
of size $n\ge n_0$. By \eqref{eq:ore}, every edge $uv$ satisfies
\[
 \frac{d_G(u)+d_G(v)}{2n}\le 1-\varepsilon.
\]
The local degree bound gives $d_G(v,V)/n\le\nu$ for every vertex $v$
and every part $V$. Thus both inequalities in
\eqref{eq:division-invariants} hold at $S=n$.

Whenever the current part size $S$ exceeds $2M$, apply
Lemma~\ref{lem:halve}. The two induced graphs have part sizes
$\lfloor S/2\rfloor$ and $\lceil S/2\rceil$, respectively, and
each satisfies \eqref{eq:division-invariants} at its own part size.
Both sizes are at least $M$ and strictly smaller than $S$.
Repeating the division therefore gives induced graphs in which
every part has size between $M$ and $2M$.

Fix one of these graphs, say $H$, and let $S$ be its part size.
Since $S^{-\alpha}\le M^{-\alpha}\le\varepsilon/2$, the first
inequality in \eqref{eq:division-invariants} gives, for every
edge $uv$ of $H$,
\[
 d_H(u)+d_H(v)
 \le 2S(1-\varepsilon+S^{-\alpha})
 \le 2(1-\varepsilon/2)S.
\]
For every vertex $v$ of $H$ and every part $W$ of $H$, the second
inequality in \eqref{eq:division-invariants} gives
\[
 \frac{d_H(v,W)}{S^{1/8}}
 \le \nu S^{7/8}(1+S^{-\alpha})
 = \frac{1}{8}\left(\frac{S}{M}\right)^{7/8}(1+S^{-\alpha})
 \le \frac{2^{7/8}}{8}(1+M^{-\alpha})<1.
\]
Here we used $M\le S\le 2M$. Thus $H$ has local degree at most
$S^{1/8}$. Theorem~\ref{th:small-local}, with $\varepsilon/2$ in
place of $\varepsilon$, now gives $S$ disjoint independent
transversals in $H$.

Each part of $H$ is the intersection of $V(H)$ with one original
part of $G$. Hence each of these transversals meets every original
part once. It is independent in $G$ because $H$ is induced.
The final graphs are vertex-disjoint, so transversals from different
final graphs are disjoint as well. To count them, fix an original
part $V$. Each final graph $H$ contributes exactly $|V\cap V(H)|$
transversals, and the sets $V\cap V(H)$ partition $V$. The total
number of transversals is therefore
\[
 \sum_H |V\cap V(H)|=|V|=n.
\]
They form a full packing of $G$.
\end{proof}

\section*{Declaration of AI use}
The author developed the proofs independently and used GPT-6.2 Astra
in OpenAI Codex primarily to explore a simplification of the author's
original proof of Lemma~\ref{lem:simultaneous} in
Section~\ref{sec:one-round-proof} and to revise the manuscript. The
author independently verified all mathematical content, reviewed and
edited the AI-assisted material, and takes full responsibility for the
manuscript.

\end{document}